%% file: main.tex
\documentclass[11pt]{article}
\usepackage[T1]{fontenc}
\usepackage{lmodern,amsmath,amssymb,amsthm,booktabs,microtype}
\usepackage[letterpaper,margin=1in,headheight=14pt]{geometry}
\usepackage{fancyhdr,xcolor}
\definecolor{ink}{HTML}{1B426B}
\usepackage[colorlinks=true,linkcolor=ink,urlcolor=ink,citecolor=ink,pdftitle={Positive discrepancy and the denominators of binary matrices},pdfauthor={Jitendra Prajapati}]{hyperref}
\newtheorem{theorem}{Theorem}[section]
\newtheorem{lemma}[theorem]{Lemma}
\newtheorem{proposition}[theorem]{Proposition}
\newtheorem{corollary}[theorem]{Corollary}

\DeclareMathOperator{\lcm}{lcm}
\begin{document}
\thispagestyle{empty}
\noindent{\sffamily\small\color{ink}Jitendra Prajapati\quad\textnormal{Independent researcher}\hfill 14 December 2026}
\par\smallskip\hrule\bigskip
{\LARGE\bfseries\noindent Positive discrepancy and the denominators\\[2pt]of binary matrices\par}
\begin{abstract}
Let $f(n)$ be the least number of edges in an $n$-uniform hypergraph
with no coloring that bisects every edge. For each $j$ we identify
an integer $P_j$ such that $f(2k)>j$ if and only if $P_j$ divides $k$.
It is the least common multiple of the denominators of positive
solutions of $Cx=\mathbf1$ over invertible binary matrices of order
at most $j$. For $p\ge2$ colors the criterion is unchanged when each
edge has size $pk$ and must meet each color in $k$ vertices.
If $s$ is the least positive integer not dividing $k$, then
$f(2k)\sim 2\log s/\log\log s$ as $s$ tends to infinity.
Nevertheless the same $s=269$ gives both $f(2k)=10$ and $f(2k)=11$.
The proof constructs a binary matrix with prescribed determinant
and nonnegative solution of the same exact denominator at nearly
the smallest order permitted by Hadamard's inequality.
\end{abstract}

\section{Introduction}

How many sets of size $2k$ does it take to prevent a common bisection?
If every set has two elements, a triangle suffices. The problem for
large $k$ depends on which small integers divide $k$. Alon, Kleitman,
Pomerance, Saks and Seymour \cite{ak} proved that the minimum $f(2k)$
is unbounded and related it to the least non-divisor
$s=\operatorname{snd}(k)$. They asked whether this parameter determines
the answer, whether $f(a+b)\ge\min\{f(a),f(b)\}$ and how to close
the gap between their upper and lower estimates.

For the exact answer, collect the least denominators of the
strictly positive solutions of $Cx=\mathbf1$, where $C$ ranges over
nonsingular binary matrices of order at most $j$. Let $P_j$ be their
least common multiple. Theorem~\ref{levels} gives
\[
                 f(2k)>j\quad\Longleftrightarrow\quad P_j\mid k.
\]
The divisibility condition comes from vertices of a polytope of
fractional covers. The challenge is to use a missing divisor even
when the total edge size is not a multiple of it. We add a short list
of columns whose sum has a prescribed residue in a finite abelian
group but whose subcollections avoid another residue.

The criterion proves the addition inequality and extends to arbitrarily
many colors. It also explains why the least non-divisor can be
misleading. For example $269$ is absent from the determinant spectrum
at order ten, whereas $283$ occurs with a strictly positive solution of
denominator $283$. Section~\ref{sec:examples} uses this gap to give
exact examples without appealing to the general criterion.
A related gap refutes the necessity direction of a conjecture of
Choi and West \cite[Conjecture 1.2]{cw} on two-part splits. Section~\ref{sec:criterion}
proves the sufficiency direction. The replacement condition using
positive denominators is necessary for every pair of parts by
Proposition~\ref{allnecessary} and sufficient when both are large.

For growth, Cherkashin and Petrov \cite[Theorem 1.2 and Section 4]{cp}
proved an $O(\log s)$ upper bound and proposed the order
$\log s/\log\log s$ of the earlier lower bound. The parameter
$\operatorname{snd}(2k)$ in their formulation lies between $s$ and $2s$.
The lower bound with leading constant two follows by inverting
\cite[Theorems 1.5--1.6]{ak}. Corollary~\ref{asymp} supplies the
matching upper bound, settling the order of growth proposed in
\cite[Conjecture 7.3.5]{rc}. More precisely, let
$R\ge4$ solve $R^{R/2}2^{-R}=s$. Then
\[
                        f(2k)=R+O(R^{0.525}).
\]
The limit is taken as $s$ tends to infinity. For example, $k$ can
be arbitrarily large and odd while $s=2$.

The auxiliary inverse problem is to realize a prescribed least
denominator $m$ in a nonnegative solution of a binary system with
all right-hand sides one. Alon and V\~u \cite[Section 4]{av} give
the optimal leading order on a subsequence and discuss the difficulty
for general $m$. The construction of \cite[Section 3]{cp} already
gives a logarithmic bound. Write $m=\sum_i\eta_i2^i$ with
$\eta_i\in\{1,2\}$. Use four variables per digit. Equations summing
any $\eta_i$ variables per group to a grand total of one force
equality within each group by swaps. Moving one selection from group
$i$ to two extra in group $i-1$ gives successive doubling, hence
initial value $1/m$. Select independent equations. Such an expansion
uses $\lfloor\log_2(m+1)\rfloor$ digits. Subtract the sum of their
place values and write the remainder in base two.
Shitov \cite{shitov} obtains the optimal leading order for prescribing
the determinant alone. Theorem~\ref{tm} imposes the determinant,
denominator and nonnegativity together, for every $m$. For large
primitive relations compare the probabilistic construction of
Kuhlmann, Oertel and Wengiel \cite[Section 3.1]{kow}, which gives
a subexponential loss at Hadamard orders. The quadratic-character
construction here gives a deterministic constant-factor bound at orders
$2(q+1)$ for odd primes $q$.

\input{exact}
\input{split-criterion}
\input{seed}
\input{denominators}

\paragraph{Further questions.}
The formula reduces exact bisection thresholds to the prime powers
occurring in positive denominators. Determining these efficiently
would avoid enumerating binary matrices. The monotonicity of the
irreducibility parameter $g$ asked in \cite[Section 5]{ak} does not
follow from its asymptotic equivalence with $t$.

\appendix
\input{gram}
\input{all-orders}

\paragraph{Methods and disclosure of AI assistance.}
OpenAI Codex was used to develop the proofs and examples, search and
check the literature, write and run the verification programs, and
draft and revise the manuscript. The accompanying Python programs
use integer and rational arithmetic for the finite certificates.
No computational extrapolation is used in the asymptotic estimates.

\end{document}

%% file: exact.tex
\section{Two gaps in the determinant spectrum}\label{sec:examples}

A \emph{block of degree $b$} is a binary matrix with every row sum $b$.
Rows stand for edges and columns for vertices. A coloring assigns
one color to each vertex, consistently across all its incident edges. Duplicate rows do not affect a coloring.
We can therefore use exactly $j$ rows when studying hypergraphs with
at most $j$ edges. We discard zero columns and restore them arbitrarily.
A subblock selects whole columns, with equal row sums again.

Let $E_j$ be the set of least common denominators of the strictly
positive solutions to $Cx=\mathbf1$ over nonsingular binary matrices
$C$ of orders at most $j$. The least common denominator is the
smallest positive integer $d$ such that $dx$ is integral.
Put
\[
 H_j=\left\lfloor(j+1)^{(j+1)/2}2^{-j}\right\rfloor,\qquad
 P_j=\lcm\{d:d\in E_j\}.
\]
A binary determinant of order at most $j$ has magnitude at most $H_j$.
Indeed, pad with an identity matrix to order $j$, replace each entry
$a$ by $1-2a$ and border with ones. Subtracting the first row from
the others gives a factor $(-2)^j$. Apply Hadamard's inequality.
Thus every $d\in E_j$ divides a nonzero determinant at order $j$ and $d\le H_j$.

\begin{lemma}\label{rays}
After collecting identical columns, the multiplicity vector of a
$j$-row block of positive degree $N$ can be written as
\[
 x=\sum_{i=1}^{t}\alpha_i v_i,\quad
 t\le 2^j-1,\quad \alpha_i\ge0,\quad
 v_i\text{ integral and nonnegative of degree }d_i\in E_j.
\]
If $M$ is divisible by all $d\in E_j$, any block of degree $2k$
splits equally provided $M\mid k$ and $k/M\ge2^j-1$.
\end{lemma}
\begin{proof}
Let $A$ list the distinct nonzero column types.
The point $x/N$ belongs to the bounded polytope
$\{z\ge0:Az=\mathbf1\}$. Its dimension is at most the number of
columns minus one. At each vertex, the columns on the positive support
are independent, since a dependence gives two-sided perturbations.
Restricting to independent rows there gives the matrix $C$ in the definition
of $E_j$. Multiply each vertex by its least denominator and use
Carath\'eodory's theorem to obtain the formula.
For the last claim use the same representation with every vertex
scaled by $M$, so the coefficients sum to $2k/M$. Taking floors
leaves at least $k/M$ whole blocks of degree $M$. Choose that many.
\end{proof}

The following observation combines the primitive block argument of
Alon and V\~u \cite[proof of Theorem 3.5.1]{av} with the padding
construction of \cite[Theorem 4.1]{ak}. For even edge size $2k$,
their condition that $\lfloor 2k/d\rfloor$ is odd says exactly that
$k\bmod d$ exceeds $2k\bmod d$.

\begin{lemma}\label{pad}
Suppose $C$ is nonsingular binary, $Cv=d\mathbf1$ with
$v$ a positive primitive integer vector. A block with $v_i$ copies
of column $i$ is indecomposable, meaning it has no subblock of degree
strictly between zero and $d$. Write $2k=ad+r$, $0\le r<d$.
If $k\bmod d>r$, then $a$ copies of the block and $r$ extra all-one
columns have no equal split.
\end{lemma}
\begin{proof}
Every regular selection from copies of the original block has counts
proportional to $v$ by invertibility. The factor is integral by primitivity,
so the degree is divisible by $d$. An equal split would use between
zero and $r$ extra columns to achieve residue $k\bmod d$.
\end{proof}

Write $L(u)=\lcm(1,\ldots,u)$ and $L(u;p)$ for the same lcm with
the integer $p$ omitted. Here and below $\operatorname{snd}(b)$ is the
least positive integer not dividing $b$.

\begin{theorem}\label{counter}
Set
\[
 W=L(268),\qquad V=L(270),\qquad K=1023 L(521;269).
\]
Then $f(2W)=f(2V)=10$ and $f(2K)=11$, whereas
\[
 \operatorname{snd}(W)=\operatorname{snd}(K)=269
       <271=\operatorname{snd}(V).
\]
These three least non-divisors are unchanged on doubling their arguments.
In addition, every eight-row block of degree $2b$, $b=255L(76;41)$,
splits equally, although $41\nmid b$ and an indecomposable eight-row
block of degree $42$ exists.
\end{theorem}
\begin{proof}
The two finite inputs are that binary determinants omit the absolute
value $41$ at order eight and $269$ at order ten. These are the
gaps for sign orders nine and eleven in Orrick \cite[Tables 2--3]{orrick}.
Appendix~\ref{gram} gives a separate verification.
Since $H_8=76$, $H_9=195$ and $H_{10}=521$, no positive multiple of
the missing value occurs at the corresponding order.
Thus Lemma~\ref{rays} with $M=L(76;41)$ or $L(521;269)$ gives the
claims about equal splitting at eight and ten rows, respectively.
For nine rows use $M=L(195)$. Both $W/M$ and $V/M$ are at least
$197\cdot199>511$. Clearly $41\nmid b$. The least non-divisor
statements follow since $269$ and $271$ are prime and $269\nmid1023$.

Here are the three witnesses for Lemma~\ref{pad}. The rows of each
matrix are written as binary strings, in order from left to right
and then down. Each accompanying vector lists column multiplicities.
\begin{center}
\begin{tabular}{@{}cl@{}}
\toprule
$d$ & Rows of $C$ and vector $v$\\
\midrule
42 & \texttt{11101110 00011110 01111001 10110101}\\
 & \texttt{11001101 11010011 00101011 01000111}\\
 & $(2,3,4,9,10,11,12,16)$\\[3pt]
283 & \texttt{0110001110 0010110110 1011101000 0111010001 0001101101}\\
 & \texttt{1100100011 1010011101 1101000110 1100111000 0001011011}\\
 & $(37,68,51,69,71,52,55,45,64,43)$\\[3pt]
269 & \texttt{11110010100 01010001001 11000111010 01101111100}\\
 & \texttt{10010110101 10110011101 10010001110 00011110000}\\
 & \texttt{10101100011 11001011101 01100010111}\\
 & $(9,71,14,127,70,40,32,26,16,91,45)$\\
\bottomrule
\end{tabular}
\end{center}
The determinants are $-42,283,-269$, respectively, and multiplication
gives $Cv=d\mathbf1$ in each case. The pairs $(k\bmod d,2k\bmod d)$
are $(148,13)$ for $(W,283)$, $(192,101)$ for $(V,283)$ and $(262,255)$
for $(K,269)$. For example the first uses $13$ extra universal
columns, too few to supply residue $148$. This proves every upper bound.
\end{proof}

Thus neither $\operatorname{snd}(n/2)$ nor $\operatorname{snd}(n)$
determines $f(n)$ exactly, even when $4\mid n$. The distinction matters. The version with $\operatorname{snd}(n)$
in \cite[Conjecture 7.3.4]{rc} already fails for $60,120$, by
\cite[Theorems 3.2 and 5.2]{cw}. Both have least non-divisor seven,
but $f(60)=5$ and $f(120)>5$. Their halves have different least
non-divisors. The pair $2W,2K$ answers the original question
about $\operatorname{snd}(n/2)$ in \cite[Section 5]{ak}. The example with $V$ also rules out
monotonicity across distinct least non-divisors. The last part
contradicts the necessary condition of Choi and West
\cite[Conjecture 1.2]{cw}, even when restricted to prime powers.
Indeed $41$ is smaller than their largest indecomposable degree
$D(8)$ yet divides neither requested part.

%% file: split-criterion.tex
\section{Which blocks always split?}\label{sec:criterion}

Theorem~\ref{counter} shows why a cutoff at the largest indecomposable
degree can fail. The following criterion uses only denominators of
vertices. It also proves the sufficiency direction of
\cite[Conjecture 1.2]{cw}, since $E_j\subseteq[1,D(j)]$ by
Lemma~\ref{pad} and row duplication. In fact, for $d\in E_j$
the integer vector $d C^{-1}\mathbf1$ is primitive. Its coordinate
gcd divides $d$ by the row equations, so a larger gcd would contradict
minimality of $d$. Here $D(j)$ denotes the maximum degree of an
indecomposable block with $j$ rows. In contrast to
\cite[Definition 2.2 and Lemma 2.3]{cw}, the obstruction below
only has to exclude the requested part.

\begin{theorem}\label{general}
Fix $j$, write $H=H_j$, $m=2^j$, and let $k,\ell$ be positive integers,
$N=k+\ell$. Consider the condition
\[
             \text{every }d\in E_j\text{ divides }k\text{ or }\ell .
\]
If $N\ge H^2$, this condition is necessary for every $j$-row block of
degree $N$ to split into degrees $k,\ell$. It is sufficient whenever
$N\ge mH+H^3$ and $\min(k,\ell)\ge(m+H)H$.
\end{theorem}
\begin{proof}
For sufficiency, take floors in Lemma~\ref{rays}. The integral remainder
is a block of degree below $mH$. The whole blocks have total degree
greater than or equal to $H^3$, so some degree $d$ occurs at least
$H$ times. Set aside all these copies for use individually.
Group the remaining whole blocks into packets with total degree
divisible by $d$, using at most $d$ blocks at a time. This can continue
while at least $d$ blocks remain, by comparing partial sums modulo $d$,
including zero. Discard the fewer than $d$ ungrouped blocks and the
integral remainder for now, losing less than $(m+H)H$ in total degree.
Divide retained degrees by $d$. The individual copies give at least
$H$ ones and each packet has value at most $H$. Their subset sums
fill the entire interval from zero to the total, since adding a
value at most one more than a filled interval's right endpoint leaves
no gap. Choose a target divisible by $d$. The other target is at
least the discarded degree, so the chosen one, after division by $d$,
is in range. Use the complement
for the other target.

For necessity we prove more. If $d\in E_j$ divides neither target and
$N\ge dH$, there is an obstruction. Choose a nonsingular binary matrix
$C$ of order $a\le j$ realizing $d$ with $C^{-1}\mathbf1>0$, and
write $B=|\det C|$. In the abelian group
$G=\mathbb Z^a/C\mathbb Z^a$ of order $B$ let $g_i=[e_i]$ be the
standard generators. The order of $[\mathbf1]$ is $d$. Thus
$x=k[\mathbf1]$ and $y=\ell[\mathbf1]$ are both nonzero.
Each $-g_i$ has a binary representative, since a column of $C$
with a one in position $i$, minus $e_i$, represents it.

We construct at most $B-1$ binary columns of total class $x+y$
with no subcollection of class $x$. Put $G_i=\langle g_1,\ldots,g_i\rangle$,
$G_0=0$, and $b_i=[G_i:G_{i-1}]$. Every class has a unique
expression $\sum_i u_i g_i$ with $0\le u_i<b_i$, obtained by taking
successive cosets from the largest index down. Write $\alpha,\beta$
for these digits of $x,y$. There are two cases.
\begin{itemize}
\item If the supports are disjoint, use $\alpha_i+\beta_i$ copies of
$e_i$ for each $i$. Replace one copy from each support by the
single column $e_i+e_{i'}$ on their two distinct indices. A subset
of class $x$ must take all the copies from the first support and
none from the other, by uniqueness. The joined pair prevents this.
\item Otherwise take the largest $h$ with both digits positive.
Above $h$ use $\alpha_i+\beta_i$ copies of $e_i$.
At $h$ use the signed count $c=\alpha_h+\beta_h-b_h$, using $|c|$
representatives of $-g_h$ if $c<0$. The difference from the required
total is in $G_{h-1}$. Fill it with its ordinary digits. A subset
of class $x$ has forced higher digits. Indeed at each index above
$h$ fewer than $b_i$ copies are present, and lower digits cannot
change the coset modulo $G_{i-1}$. Its signed count at $h$
would have to equal $\alpha_h$ modulo $b_h$. For $c\ge0$ the largest
available count $c$ is below $\alpha_h$. For $c<0$ the lowest
available count is strictly above $\alpha_h-b_h$, while the highest
is zero. Both cases exclude that residue.
\end{itemize}
The count is at most $\sum_i(b_i-1)\le\prod_i b_i-1=B-1$.
If $z$ is the sum of these columns, $u=C^{-1}(N\mathbf1-z)$ is
integral. Each entry of $C^{-1}\mathbf1$ is at least $1/d$, and
for each binary column $v$ every coordinate of $C^{-1}v$ is at most
$H/B$ in magnitude by Cramer's rule. Thus
$u_i\ge N/d-(B-1)H/B\ge H/B>0$.
Adjoin $u_i$ copies of column $i$ of $C$ to the constructed columns.
The result has degree $N$ and no degree-$k$ subblock, as the adjoined
columns have zero class. Duplicate rows to reach $j$.
\end{proof}

For the converse construction we use the following variant of
column complementation, compare \cite[Section 3.5]{av}.

\begin{lemma}\label{completion}
Let $A$ be binary of size $(a-1)\times a$, with signed cofactor
vector $\pm w$ for a primitive integer vector $w$. Put
$S(w)=\sum_{w_i<0}|w_i|=d>0$. Complement each column for which
$w_i<0$ and append the row indicating those columns. The resulting
matrix $D$ satisfies
\[
                D|w|=d\mathbf1,\qquad |\det D|=d .
\]
In particular $d\in E_a$.
\end{lemma}
\begin{proof}
Subtract the last row from each earlier row. This leaves $A$ with
signs reversed on the chosen columns, annihilating $|w|$. After
undoing the column sign reversals the last row is the negative of the
indicator. Expansion along it proves the determinant assertion.
The least denominator is $d$ by primitivity. If $w$ has zeros,
retain the positive support of $|w|$ and choose independent rows
on it, as in Lemma~\ref{rays}.
\end{proof}

\begin{theorem}\label{levels}
For every $j,k\ge1$ and every integer $p\ge2$, every $j$-row block
of degree $pk$ splits into $p$ blocks of degree $k$ if and only if
$P_j\mid k$.
\end{theorem}
\begin{proof}
Here is a useful observation. Universal splitting implies splitting
into $k$ and $(p-1)k$. Whenever this forces $d\mid k$ or
$d\mid(p-1)k$ for $d\in E_j$, it actually forces $d\mid k$.
Otherwise $pk\bmod d=k\bmod d=r>0$. Use $\lfloor pk/d\rfloor$
copies of the primitive degree-$d$ block and $r$ universal columns
as in Lemma~\ref{pad}. Each of the $p$ classes would require at
least $r$ universal columns.

For $j\le5$ the successive values of $P_j$ are $1,1,2,6,60$.
The bounds $H_j=1,1,2,3,6$ give the upper divisibilities.
The matrices $J-I$ of order $i+1$ realize $i$ for $1\le i\le4$.
For $5$ use the first line of the table below. The classification
of two-part splits in \cite[Theorems 2.1, 3.2 and 5.2]{cw} forces, respectively,
no condition at one or two rows, then divisibility of one part by
$2$, then by each of $2,3$, then by each of $3,4,5$ (the chosen part
can vary). Apply the observation to obtain necessity.
Conversely their conditions for $(k,(r-1)k)$ hold for each $r\ge2$
when $P_j\mid k$. The additional four-row requirement is that
the smaller part exceed one. At five rows it must exceed seven and
differ from eleven. The respective lower bounds six and sixty suffice.
Split repeatedly.

For larger $j$ we give the numerical details ensuring the size
conditions in Theorem~\ref{general}. In this table a row of a binary
matrix is encoded by the integer with those bits, most significant
first, padded on the left to its order. In each line $Cv=d\mathbf1$,
$|\det C|=d$ and $\gcd(v_i)=1$.
\begin{center}\small
\begin{tabular}{@{}rll@{}}
\toprule
$d$& Rows of $C$ & $v$\\
\midrule
5&7, 11, 19, 29, 30 & $(1,1,1,2,2)$\\
7&25, 48, 43, 37, 28, 22 & $(3,4,1,2,1,2)$\\
8&39, 51, 42, 60, 29, 22 & $(1,2,3,2,4,1)$\\
9&58, 61, 43, 38, 14, 19 & $(1,2,1,3,5,2)$\\
11&27, 92, 110, 53, 23, 67, 82 & $(5,2,4,1,1,2,4)$\\
13&98, 60, 113, 69, 104, 90, 59 & $(6,4,1,3,5,3,2)$\\
17&62, 88, 76, 99, 87, 11, 61 & $(7,2,1,9,1,4,4)$\\
\bottomrule
\end{tabular}\end{center}

Also $E_j$ contains every positive $d<2^{\lfloor j/2\rfloor}$.
Start with the binary equation on two variables whose sum is zero,
with kernel vector $(-1,1)$. Process the bits of $d$ after its leading
one. For the bit $\varepsilon$ append a variable equal to the negative
of the sum of the negative coordinates, giving $S=S(w)$. Then append
the negative of this variable plus, inside the negation, the original
positive unit if $\varepsilon=1$. The new coordinate is $-(S+\varepsilon)$,
so the mass becomes $2S+\varepsilon$. Each row has a fresh unit pivot.
The minor omitting the initial negative coordinate stays unimodular,
so Lemma~\ref{completion} applies with at most $j$ variables.

Let $L_6=2520$ and, for $j\ge7$, let
$L_j=\lcm(2520,11,13,17,L(2^{\lfloor j/2\rfloor}-1))$.
We have proved $L_j\mid P_j$. The required inequalities are
\begin{align}
 2L_{j-1}&\ge H_j^2 &&(j\ge7),\label{induct}\\
 2L_j&\ge 2^jH_j+H_j^3,\qquad
 L_j\ge(2^j+H_j)H_j &&(j\ge6).\label{packet}
\end{align}
For $6\le j\le14$ substitute the values
\[
 (H_6,\ldots,H_{14})=(14,32,76,195,521,1458,4248,12867,40389).
\]
For larger indices use $L(u)\ge2^{u-1}$. Indeed
$u\binom{u-1}{i}$ divides $L(u)$ since each prime power contributes
either zero or one in the factorial valuation difference.
Take the largest binomial coefficient and compare to the average.
For $j\ge14$,
\[
 L_j\ge2^{2^{\lfloor j/2\rfloor}-2}\ge(j+1)^{3(j+1)/2}.
\]
The second inequality holds at $14,15$ and propagates in steps of
two since $(j+3)\log(j+3)<2(j+1)\log(j+1)$ in this range.
This bound exceeds $H_{j+1}^2$. For \eqref{packet} use
$2^j,H_j\le(j+1)^{(j+1)/2}$.

For necessity, duplicate rows to pass to every smaller order.
At $j=6$, $60\mid k$ by the five-row case. Thus $pk\ge120>7H_6$,
so the necessity proof of Theorem~\ref{general} and the observation
force $7\mid k$. Now $pk\ge840>H_6^2$ and all $d\in E_6$ divide $k$.
At each later order apply \eqref{induct} and the same argument.
Conversely $P_j\mid k$ implies \eqref{packet} supplies the sufficient
bounds at every split into $k$ and $(r-1)k$, $r=p,\ldots,2$.
\end{proof}

\begin{corollary}\label{addition}
For integers $p\ge2$ and $k\ge1$, let $f_p(pk)$ be the minimum number of edges in a $pk$-uniform
hypergraph with no coloring having $k$ vertices of each of $p$ colors
on every edge. Then
\[
 f_p(pk)=f(2k)=\min\{j:P_j\nmid k\},\qquad
 f(a+b)\ge\min(f(a),f(b))
\]
for all positive $a,b$.
\end{corollary}
\begin{proof}
The minimum exists by the binary construction above. For even $a,b$
use closure of multiples of $P_j$ under addition at each level.
For an odd argument the minimum on the right is one.
\end{proof}

%% file: seed.tex
\section{A primitive relation from quadratic characters}
\label{sec:paley}

For an odd prime $q$, write $P$ for the permutation matrix of a cyclic
shift of length $q$, and $\chi$ for the Legendre symbol modulo $q$,
with $\chi(0)=0$. Put
\[
 G=\sum_{x\bmod q}\chi(x)P^x,\qquad
 \eta=\chi(-1),\qquad J=\mathbf1\mathbf1^T.
\]
The identities
\[
 G\mathbf1=0,\qquad G^T=\eta G,\qquad
 GG^T=qI-J,\qquad G^2=\eta(qI-J)
\]
follow from character autocorrelation. Indeed, for $a\ne0$,
the sum of $\chi(x)\chi(x+a)$ equals the sum of $\chi(x/(x+a))$
over $x\ne-a$, which is $-1$ because the ratios run over the
field except for $1$.

\begin{lemma}\label{seed}
For every odd prime $q$, put $h=2(q+1)$. There is an explicit
binary $h\times(h+1)$ matrix $B_0$ with first row all ones and
coprime maximal minors, one of magnitude at least
$c h^{h/2}2^{-h}$ for an absolute $c>0$.
\end{lemma}
\begin{proof}
First construct a sign matrix with maximal minors of gcd $2^{h-1}$
and one of size at least $c' h^{h/2}$.
Choose the direction of the shift so that $P$ acts as multiplication by $z$ in the basis $1,z,\ldots,z^{q-1}$ modulo $z^q-1$. For a polynomial $f$, the cokernel of $f(P)$ over a field $K$ is
$K[z]/(z^q-1,f(z))$, with the first unit vector $e$ mapping to the
class of $1$. In particular, if this quotient has dimension at most
one, adjoining $e$ gives full row rank. Write
$g(z)=\sum_{x=0}^{q-1}\chi(x)z^x$. For any nontrivial $q$th root
$z$ in a field, $g(z)^2=\eta q$ by the identities above.

For any $q\times q$ matrix $M$ put
\[
 \widehat M=\begin{pmatrix}M&\mathbf1\\\eta\mathbf1^T&1\end{pmatrix},
 \qquad L=\operatorname{diag}(I_q,0).
\]
Set $C=G-2P$ and form
\[
 B=\begin{pmatrix}\widehat C+L&\widehat C-L\\
                 \widehat G-L&-\widehat G-L\end{pmatrix}
   =\begin{pmatrix}\widehat C&L\\-L&\widehat G\end{pmatrix}
    \begin{pmatrix}I&I\\I&-I\end{pmatrix}.
\]
Every entry of $B$ is a sign. Append the column obtained from its
first column by flipping its entry in row $q+2$. Thus the extended
column lattice contains twice the first unit vector of the second
block.

In the first block factor of $B$, eliminating both border pivots
leaves
\[
 \begin{pmatrix}C-\eta J&I\\-I&G-\eta J\end{pmatrix},
\]
since the last row and column of $L$ vanish. The upper-right identity
now allows reduction by integral unimodular operations to a unit block
and
\[
 F=I+(G-\eta J)(C-\eta J).
\]
Throughout these row operations the extra column supported on the
first entry of the second block remains in place, since the last
block-row operation subtracts $G-\eta J$ times the upper block from
the lower. Thus $|\det B|=2^{q+1}|\det F|$.

Over every odd characteristic the second block factor of $B$ is
invertible. The polynomial defining $F$ takes value
$1+(-\eta q)(-2-\eta q)=(1+\eta q)^2$ at $z=1$, which is nonzero
in characteristic $q$. In any other odd characteristic a nontrivial
$q$th root annihilating this polynomial satisfies
\[
 2zg(z)=1+\eta q,\qquad z^2=(1+\eta q)^2/(4\eta q).
\]
Squaring permutes the $q$th roots since $q$ is odd, so there is
at most one such root. If $1+\eta q=0$ there is none. Outside
characteristic $q$ the polynomial $z^q-1$ is separable. In
characteristic $q$ its only root is $1$, where $F$ is nonzero.
Thus the cokernel of $F$ has dimension at most one in every odd
characteristic. The extra column gives full row rank by the
description of that cokernel above.

It remains to check the precise power of two. On the integral
sum-zero lattice $\mathcal L=\{x\in\mathbb Z^q:\mathbf1^Tx=0\}$,
$F$ restricts to $2T$, where $T=((1+\eta q)/2)I-PG$. Modulo two,
$G\equiv J-I$ and $(1+\eta q)/2$ is odd, because
$\eta q\equiv1\pmod4$. Thus $T$ induces $I+P$ on
$\mathcal L/2\mathcal L$, identified with the sum-zero subspace
over the binary field. This map is invertible there, since the only
fixed vectors of a single cycle are constant, and a constant binary
vector of odd length with zero sum is zero. On
$\mathbb Z^q/\mathcal L$, $F$ acts by $(1+\eta q)^2$, precisely
four times an odd integer. Thus $\det F$ is $2^{q+1}$ times an
odd integer, and $\det B$ is $2^{2q+2}$ times an odd integer.

To see the loss of a single factor of two in the gcd, let $v$ be
the appended sign column. We compute one entry of $B^{-1}v$
to determine the power of two in a second maximal minor.
Under inversion of the first block factor of $B$, a right hand side
supported at the first entry of the second block with value $2$
produces core vectors $x,y$ in the two blocks satisfying
\[
 (C-\eta J)x+y=0,\qquad -x+(G-\eta J)y=2e.
\]
Hence $Fx=-2e$, and the border variables are
$-\eta\mathbf1^Tx$ and $-\eta\mathbf1^Ty$.
Summing the equations gives
\[
 \mathbf1^T x=\frac{-2}{(1+\eta q)^2},\qquad
 \mathbf1^T y=(2+\eta q)\mathbf1^T x.
\]
Multiplication by the inverse of the second block factor makes the
last coordinate of the second block
\[
 -\eta(\mathbf1^T x-\mathbf1^T y)/2
        =-\frac{\eta}{1+\eta q}.
\]
The sign of this value is immaterial. The actual right hand side $v$
differs from the first column of $B$ by plus or minus this supported
column, so the same denominator occurs in $B^{-1}v$. Since
$1+\eta q$ is exactly twice an odd integer, Cramer's rule gives a
maximal minor with precisely $2^{2q+1}$ as its power of two. Every
sign determinant of order $2q+2$ is divisible by that power by
subtracting one row from all others. Thus the gcd of all maximal
minors is $2^{2q+1}$.

\paragraph{Determinant estimates.}
Over $\mathbb C$, on nontrivial $q$th roots $z$, we have
$|g(z)|=\sqrt q$. The corresponding eigenvalues of $F$ are
\[
 (1+\eta q)(1-v_z),\qquad v_z=\frac{2zg(z)}{1+\eta q}.
\]
Now $\sum_{z^q=1}zg(z)=q\chi(-1)=q\eta$ by orthogonality. Hence
$|\sum_{z\ne1}v_z|=O(1)$ and $\sum_{z\ne1}|v_z|^2=O(1)$.
For large $q$ all $|v_z|\le1/2$. Applying
$\log|1-v|=-\operatorname{Re}v+O(|v|^2)$ to the product and including
the eigenvalue at $1$ gives
\[
 |\det B|\ge c_1 2^{q+1}|1+\eta q|^{q+1}
              \ge c_2 (2q+2)^{q+1}.
\]
The parity calculation ensures nonvanishing for the finitely many
smaller primes, so absolute constants suffice.

Finally flip signs of columns of the extended matrix so its first row
is all ones. Keep that row and replace each other row by half the
first row minus half of that row. This gives $B_0$. Each maximal minor
changes in magnitude by the same factor $2^{1-h}$.
\end{proof}

%% file: denominators.tex
\section{Prescribing a denominator}\label{sec:lift}
Define $t(m)=\min\{j:m\in E_j\}$. This agrees with the square
nonnegative formulation of \cite[Section 4]{av} and the formulation
using a binary matrix with a unique nonnegative solution in
\cite[Section 4]{ak}. In either case independent columns on the
positive support and a choice of independent rows give the reduction
in Lemma~\ref{rays}. Conversely a nonsingular matrix with positive
solution is admissible for either definition.

The next step uses short integer rows. Rounded B\'ezout completion
for target one appears in \cite[Section 3.2, Algorithm 1]{chen}. For the encoding
of a bounded signed row by logarithmically many binary rows see
\cite[Corollary 8]{shitov}. Here the difficulty is to control the
total negative mass of the new coordinates. Every intermediate digit
will be represented by nonnegative variables, using three shared
negative coordinates to translate all the equations.

\begin{lemma}\label{lift}
Let $B_0$ be as in Lemma~\ref{seed}, with signed cofactor vector $c$.
Write $S=S(c)>0$. For each integer $r$ with $0\le r<S$ one can extend $B_0$ to a binary
matrix with one more column than rows, by adding $O(\log h)$ rows.
Its signed cofactor vector, up to overall sign, is an extension $w$ of
$c$ with a distinguished coordinate $-1$ and
\[
                       S(w)=5S+r+1 .
\]
\end{lemma}
\begin{proof}
Throughout the construction a new equation sets a fresh variable
equal to the negative sum of a subset of previous variables. The new
coefficient block is unit triangular. Deleting any original column
therefore preserves its original maximal minor up to sign, so the
cofactor vector is the tracked extension up to overall sign.

Since $\sum c_i=0$, the positive and negative coordinates each
have total magnitude $S$. Add three variables equal to $-S$ by using
the sum of the positive coordinates three times. For each of $t=r,1$
choose an integral row $a_0$ with $a_0^\top c=-t$ by primitivity.
Write $a_0=-tc/(c^\top c)+B_0^\top u$ and subtract
$B_0^\top v$ where $v$ rounds $u$ to the nearest integer vector.
The resulting integer vector $a$ satisfies
\[
 a^\top c=-t,\qquad
 \|a\|_\infty\le S/\|c\|_\infty+h/2\le 1+3h/2 .
\]
Express $a=\sum_{j=0}^{L-1}(-2)^j b_j$ with binary vectors $b_j$
and $L=O(\log h)$. For example, take $L=2k$ with
$(4^k-1)/3\ge1+3h/2$. The $4^k$ scalar strings have distinct values
by successive reduction modulo two and fill the interval from
$-2(4^k-1)/3$ to $(4^k-1)/3$.

Set $y_L=0$ and $y_j=-2y_{j+1}-b_j^\top c$, so $y_0=t$.
Inducting from $j=0$ gives $|y_{j+1}|\le(|y_j|+S)/2\le S$.
Implement the recursion in descending order by adding two copies of
$z_j=S+y_j$. For each copy take the equation
\[
       z_j+z_{j+1}+z'_{j+1}+b_j^\top c+(-S)+(-S)+(-S)=0,
\]
where $z'_{j+1}$ denotes the second copy and the three shifts are
distinct variables. At $j=L-1$ omit both successor terms and use
only one shift. This notation displays the values on the tracked
vector. The homogeneous equations use the corresponding coordinates
as unknowns. The $z$ variables contribute no negative mass.

Use both encodings with the same shifts. Append the negative of
$z_0$ from the first encoding, equal to $-(S+r)$. Append the negative
of the sum of $z_0$ from the second encoding and a shift, equal to
$-1$. The negative mass is now $S+3S+(S+r)+1$, as required.
\end{proof}

All logarithms with subscript two are in base two. Let $\Phi(x)=\tfrac12 x\log_2 x-x$ and let $R(m)\ge4$ be the unique
real solution of $\Phi(R(m))=\log_2 m$.

\begin{theorem}\label{tm}
For every positive integer $m$ there is a nonsingular binary matrix
$D$ of order at most $R(m)+O(R(m)^{0.525})$ with
\[
 |\det D|=m,\qquad D^{-1}\mathbf1\ge0,\qquad
 (D^{-1}\mathbf1)_i=1/m\ \text{ for some }i .
\]
Moreover $R(m)-O(1)\le t(m)\le R(m)+O(R(m)^{0.525})$.
\end{theorem}
\begin{proof}
Since the least denominator divides the absolute determinant,
the binary determinant bound gives
$\log_2 m\le\log_2 H_{t(m)}\le\Phi(t(m))+O(\log(2t(m)))$.
Since $\Phi'(x)=\tfrac12\log_2 x+O(1)$, this gives the lower estimate.
For bounded targets use the bit construction from Theorem~\ref{levels}.
For large $m$ take the largest $h=2(q+1)$ with $q$ an odd prime and
\[
          5(h+1)^{(h+3)/2}2^{-h}+1\le m .
\]
The logarithm of the left side is $\Phi(h)+O(\log h)$ in base two,
so the real cutoff differs from $R=R(m)$ by $O(1)$.
The prime interval theorem of Baker, Harman and Pintz
\cite[Theorem 1]{bhp} gives $h=R+O(R^{0.525})$.
The binary determinant bound and Lemma~\ref{seed} imply
\[
        c_0\,2^{\Phi(h)}\le S\le(h+1)^{(h+3)/2}2^{-h}.
\]
Write $m-1=(5+\ell)S+r$ with $\ell\ge0$ and $0\le r<S$.
Then $\log_2(1+\ell)=O(R^{0.525}\log R)$.

Use Lemma~\ref{lift}. For $\ell>0$ take a separate binary homogeneous
system of corank one in the variables, with signed cofactor vector
$u$ up to sign, negative mass $\ell$ and a distinguished $u_i=-1$.
Couple the two systems by one row adding that coordinate to the sum
of the original positive $c$-coordinates and setting the result to zero.
The combined kernel vector is $(w,Su)$. The second system with the
unit selector row at $i$ has determinant of magnitude one, by expansion.
Deleting the distinguished $-1$ of $w$ therefore still gives a unit
minor by block triangularity. The coupled system has negative mass
$m$ and retains the first distinguished $-1$. If $\ell=0$ no coupling
is required.

First use the bit construction for the second system, costing
$O(\log(1+\ell))$ variables when present. This proves the homogeneous
construction with $O(R(m))$ variables for every $m$, retaining the
unit coordinate. Now use that already proved bound for $\ell$ in the
second system. Since $R(v)=O(\log v/\log\log v)$ for large $v$,
the extra cost is $O(R^{0.525})$. Indeed for
$\ell\le2^{R^{0.525}}$ even the bit bound suffices, and above this
cutoff $\log\log\ell$ is of order $\log R$. This is a two-step bound,
with no recursive assumption. Use Lemma~\ref{completion} to finish.
\end{proof}

\begin{corollary}\label{asymp}
As $s=\operatorname{snd}(k)$ tends to infinity,
uniformly in $p\ge2$,
\[
       R(s)-O(1)\le f_p(pk)\le R(s)+O(R(s)^{0.525}).
\]
The minimum number $g(m)$ of edges of an $m$-uniform hypergraph
admitting no vertex subset meeting every edge in the same number
strictly between $0$ and $m$ also satisfies $g(m)\sim R(m)$.
\end{corollary}
\begin{proof}
By Theorem~\ref{levels}, $f(2k)$ is the least $t(d)$ over positive
integers $d$ not dividing $k$. Each such $d$ is at least $s$, and
$s$ itself is eligible. Use Theorem~\ref{tm} and monotonicity of $R$.
For $g$ use $g(m)\le t(m)$ by Lemma~\ref{pad}. Conversely, in
Lemma~\ref{rays} an indecomposable block either consists of one
primitive block or has all coefficients below one. Thus
$m\le 2^{g(m)}H_{g(m)}$. Taking logarithms gives
$\log_2 m\le\tfrac12 g(m)\log_2 g(m)+O(\log(2g(m)))$.
Since $R(m)\sim 2\log m/\log\log m$, inversion gives the claim.
\end{proof}

%% file: gram.tex
\section{Checking the two finite exclusions}\label{gram}
We include a reproducible check of the two inputs from
\cite[Tables 2--3]{orrick}. It suffices to exclude a sign determinant
of magnitude $t2^{n-1}$ at $(n,t)=(9,41),(11,269)$ by the bordering
argument. Flip rows so each has an even number of negative signs,
possible as $n$ is odd. The Gram matrix $G$ must be positive definite
with diagonal $n$, off-diagonal entries congruent to $n\bmod4$ and
of absolute value below $n$, and determinant $t^2 4^{n-1}$.

Order the permitted entries by increasing absolute value, labelling
them from zero. Read the strict upper triangle by rows.
The search keeps at least one lexicographically maximal labelling
under simultaneous permutations. Its first label is globally largest.
Among columns tied on earlier rows the next labels are nonincreasing.
For completed rows $i<k$, compare their labels in column order skipping
$i,k$. The first difference must favor $i$, since otherwise transposing
$i,k$ increases the word. These necessary tests suffice for pruning.
They need not give unique representatives.

After $k$ rows let $P$ be the leading block, $d=\det(P)/4^{k-1}$
and $S$ the Schur complement multiplied by $d/4$. Initially $d=4$
and $S=G$. Write $m=n-k$. Each entry of $S$ is a bordered minor
divided by $4^k$, integral by row subtraction. An unchosen entry
can be initialized to the first allowed value. Changing it by $4a$
adds $da$ to the corresponding entry of $S$. For pivot $p=S_{11}$
of the remaining matrix, set $d'=p$ and
\[
 S'_{ij}=(pS_{ij}-S_{i1}S_{1j})/d\qquad(i,j>1).
\]
Indeed $\det G/4^{n-1}=\det S/d^{m-1}$, invariant under the update.
When $m\ge2$, each next diagonal depends on one choice in the current
row and must be positive. Take its maximum over unassigned choices.
If the product of these upper bounds and the already chosen diagonals
is below $t^2 p^{m-2}$, Hadamard's inequality excludes every completion.
At $m=1$ compare the pivot to $t^2$ directly.

The accompanying \texttt{checks/gaps.py} uses arbitrary-precision
integers. At orders nine and eleven it visits $121$ and $35\,398$
leaves respectively, with no target hits. As a positive control the
same runs recover, up to permutation, the normalized Gram matrices
of supplied examples for $t+1$ in each order. No claim of exhaustive
classification of sign matrices is needed.

%% file: all-orders.tex
\section{Removing the size restriction on necessity}\label{sec:small}

\begin{proposition}\label{allnecessary}
If all $j$-row blocks of degree $k+\ell$ admit a split into positive
degrees $k,\ell$, then each $d\in E_j$ divides $k$ or $\ell$, for
every $j\ge1$.
\end{proposition}
\begin{proof}
Suppose the assertion holds at $j-1$. By duplicating rows the
splitting property descends to that order. It follows that
$P_{j-1}\mid k\ell$ and hence
\[
                   N=k+\ell\ \ge\ 2\sqrt{P_{j-1}}.
\]
The enumeration below gives $E_j=\{1,\ldots,b\}$ with
$b=1,1,2,3,5$ for $j=1,\ldots,5$, respectively. The classifications
quoted in Theorem~\ref{levels} therefore give the base cases.

We use a refinement of the obstruction in Theorem~\ref{general}
when $N\ge H_j$. Suppose $d$ divides neither target and a positive
basis $C$ of denominator $d$ and absolute determinant $d$ has binary
representatives of every class in $\mathbb Z^a/C\mathbb Z^a$, where
$a\le j$ is its order. Take just one binary column $v$ representing
$N[\mathbf1]$. Neither the empty subset nor this column has class
$k[\mathbf1]$. The vector $C^{-1}(N\mathbf1-v)$ is integral with
entries at least $(N-H_j)/d$. Appending the indicated columns of
$C$ therefore prevents a split.

For $j=6,7$ the respective bounds $2\sqrt{60}>14$ and
$2\sqrt{2520}>32$ suffice. The two sets $E_j$ are the integer
intervals $[1,9]$ and $[1,18]$. The following bases supply single
column representatives for every new denominator. As in
Section~\ref{sec:criterion}, each integer encodes one row.
For each line calculate $C^{-1}\mathbf1$ and $|\det C|$, and count
the distinct fractional parts of $C^{-1}v$ coordinatewise as $v$
runs over the $2^a$ binary vectors. The solution is positive with
denominator $d$, the determinant magnitude is $d$, and the count is
$d$. The entries for $29,31,37$ are used only to lower-bound $P_8$.
\begin{center}\small
\begin{tabular}{@{}rl@{\qquad}rl@{}}
\toprule
$d$ & Rows of $C$ & $d$ & Rows of $C$\\
\midrule
6 & 15,23,27,39,61,62 & 14 & 7,11,61,93,109,115,126\\
7 & 7,11,19,35,61,62   & 15 & 7,27,61,93,107,115,126\\
8 & 7,27,43,51,61,62   & 16 & 7,29,43,75,109,115,126\\
9 & 7,11,29,45,51,62   & 17 & 7,11,29,62,94,109,115\\
10 & 7,27,43,51,75,125,126 & 18 & 7,30,45,51,75,110,117\\
11 & 7,59,91,107,115,125,126 & 29 & 7,11,29,62,109,173,222,243\\
12 & 7,11,51,83,99,125,126 & 31 & 7,29,43,126,190,203,237,243\\
13 & 7,27,43,75,115,125,126 & 37 & 29,43,118,158,173,179,199,249\\
\bottomrule
\end{tabular}
\end{center}

For completeness, here is the exhaustive test for $E_j$ through
seven. For each order $a=2,\ldots,7$, a primitive numerator $w$ of
a positive solution satisfies $1\le w_i\le H_{a-1}$. In Cramer's
rule the replaced column is all ones, so subtracting one row from
the others and changing column signs gives a binary minor of order
$a-1$. Reducing to a common denominator cannot increase the
numerators. Enumerate nondecreasing positive primitive $a$-tuples
with this bound, since columns may be permuted. Group the binary
rows $b$ by their sum $b^\top w$. A group of rank $a$ gives exactly
a basis of that denominator, by primitivity, and every basis occurs
in this test. Starting with $E_1=\{1\}$, the cumulative maxima are
$1,1,2,3,5,9,18$ with no holes. The program \texttt{checks/small.py}
implements both finite tests.

For $j\ge8$ it suffices that $4P_{j-1}\ge H_j^4$, by
Theorem~\ref{general}. For $8\le j\le16$ this follows by substituting
the divisor
\[
 \lcm\big(L(18),\,L(2^{\lfloor(j-1)/2\rfloor}-1),\,b_j\big),
 \qquad b_8=1,\qquad b_j=29\cdot31\cdot37\quad(j\ge9),
\]
using the binary construction in Theorem~\ref{levels} and the table.
For $j\ge17$ we have $2^{\lfloor(j-1)/2\rfloor}\ge2(j+1)\log_2(j+1)$
by checking $17,18$ and advancing two steps at a time. The bound
$L(u)\ge2^{u-1}$ now gives $4P_{j-1}\ge(j+1)^{2(j+1)}\ge H_j^4$.
This completes the induction.
\end{proof}